\documentclass[a4paper,12pt,headings=normal,parskip=half]{scrartcl}

\usepackage[american]{babel}
\usepackage[T1]{fontenc}
\usepackage{lmodern}

\usepackage{fullpage}
\usepackage{authblk}
\usepackage{enumitem}
\addtokomafont{sectioning}{\rmfamily}

\usepackage{amsmath, amssymb, amsthm}
\usepackage{mathtools}
\usepackage{dsfont}
\usepackage{nicefrac}

\usepackage{xcolor}
\definecolor{navy}{RGB}{38, 70, 83}
\usepackage[colorlinks=true, linkcolor=navy, citecolor=gray, urlcolor=black]{hyperref}
\usepackage[capitalize,noabbrev]{cleveref}

\theoremstyle{definition}
\newtheorem{theorem}{Theorem}
\newtheorem{lemma}[theorem]{Lemma}
\newtheorem{conjecture}[theorem]{Conjecture}
\crefname{conjecture}{Conjecture}{Conjectures}

\newcommand{\titledname}{}
\newtheorem*{titledinner}{\titledname}
\newenvironment{titled}[1]
  {\renewcommand{\titledname}{#1}\begin{titledinner}}
  {\end{titledinner}}

\makeatletter
\def\thm@space@setup{\thm@preskip=0pt
\thm@postskip=0pt}
\makeatother

\title{\Large A counterexample to the path energy conjecture}
\author{\normalsize Tobias Hofmann}
\date{}

\begin{document}
\maketitle

\begin{abstract}
\begin{titled}{Abstract}
The path matrix, also known as connectivity matrix, of a graph is the matrix whose off-diagonal $v$-$w$ entry is the maximum number of internally vertex-disjoint paths between vertices $v$ and $w$, and which has only zeros on its diagonal.
The path energy is the sum of the absolute values of the eigenvalues of this matrix.
Shikare, Malavadkar, Patekar, and Gutman conjectured that the path energy of a connected graph on $n$ vertices is at most $2(n-1)^2$.
In this article, we disprove this conjecture by an explicit counterexample.
\end{titled}

\vspace{\baselineskip}
\begin{titled}{Keywords}
path matrix, connectivity matrix, path energy, local connectivity
\end{titled}

\vspace{\baselineskip}
\begin{titled}{MSC 2020}
05C50, 05C40
\end{titled}
\end{abstract}

\section{Introduction}\label{sec:introduction}

Throughout this article, graphs are simple and undirected.
For distinct vertices $v$ and $w$ of a graph, we denote by $\kappa(v,w)$ the maximum number of \emph{independent}, meaning internally vertex-disjoint, $v$-$w$ paths.
The \emph{path matrix} $P(G)$ of a graph $G$, also known as \emph{connectivity matrix}, has the entry $\kappa(v,w)$ in row $v$ and column $w$ for $v\neq w$, and only zeros on its diagonal.
The \emph{path energy} $\mathcal{E}(G)$ is the sum of the absolute values of the eigenvalues of $P(G)$.
Shikare, Malavadkar, Patekar, and Gutman~\cite{shikare2018path} conjectured the following upper bound.

\begin{conjecture}\label{conj:pathenergy}
Any connected graph $G$ on $n$ vertices satisfies
\begin{equation*}
    \mathcal{E}(G) \le 2(n-1)^2,
\end{equation*}
where equality holds only for $G = K_n$.
\end{conjecture}

A proof attempt in~\cite{ilic2019path} yielded only a partial result, as noted in~\cite{hofmann2022edge}, and the conjecture remained open, as discussed in~\cite{narke2027path}.
We show that the bound does not hold in general.

\begin{theorem}\label{thm:main}
There is a connected graph $G$ on $n=10\,280\,960$ vertices with
\begin{equation*}
    \mathcal{E}(G) > 2(n-1)^2.
\end{equation*}
\end{theorem}

\begin{titled}{Strategy}
As $\operatorname{trace} P(G)=0$, all positive eigenvalues sum up to $\nicefrac{1}{2}\,\mathcal{E}(G)$.
In a counterexample, they thus must add up to more than $(n-1)^2$.
For comparison, the complete graph $K_n$ attains the conjectured bound and has a single positive eigenvalue $(n-1)^2$.
So we aim for a graph relatively close to $K_n$ whose largest eigenvalue is only a little smaller than $(n-1)^2$, but with many more positive eigenvalues.
To achieve this, we have to lower $\kappa(v,w)$ for many pairs of vertices $v$ and $w$ by deleting not too many edges.
To lower many local connectivities at once, we replace every vertex $i$ of a base graph $H$ by a large clique $A_i$ and a small clique $B_i$.
If we join them suitably, deleting the few edges between $B_i$ and $B_j$ lowers $\kappa(v,w)$ for all $v\in A_i$ and $w\in A_j$.
We delete these edges if and only if $ij$ is an edge of~$H$.
If the cliques are chosen large enough, every negative eigenvalue of $H$ yields a positive eigenvalue of the path matrix, whereas the largest eigenvalue decreases as the degree of~$H$ grows.
So we look for a graph $H$ of low average degree whose negative eigenvalues have a large sum of absolute values.
Our counterexample is built in two steps.
First, from the Cartesian product $K_4\mathbin{\square}K_4$, we obtain a $120$-regular base graph $H$ on $256$ vertices, whose $135$ negative eigenvalues are all equal to~$-8$.
Our counterexample then arises by replacing the vertices of $H$ by cliques of suitable sizes as described above.
\end{titled}

\begin{titled}{Notation}
We use $I$ and $\mathds{1}$ to denote the identity matrix and the all-ones vector of appropriate sizes.
Furthermore, we write $\mathds{1}_X$ for the characteristic vector of a set~$X$ and $A(G)$ for the adjacency matrix of a graph~$G$.
\end{titled}

\section{Construction}\label{sec:construction}

Consider the $4\times 4$ rook's graph $R\coloneqq K_4\mathbin{\square}K_4$.
Take as vertices of the base graph $H$ the $256$ pairs $(i_1,i_2)$ with $i_1,i_2\in V(R)$.
Further, let two vertices $i=(i_1,i_2)$ and $j=(j_1,j_2)$ form an edge of $H$ if and only if exactly one of $i_1j_1$ and $i_2j_2$ is an edge of~$R$.

\begin{lemma}\label{lem:base-graph}
The graph $H$ is $120$-regular.
Any two distinct vertices of $H$ have exactly $56$ common neighbors.
The eigenvalues of $A(H)$ are $120$, $8$, and $-8$ with multiplicities $1$, $120$, and $135$, respectively.
\end{lemma}
\begin{proof}
Since $R$ is $6$-regular and any two distinct vertices of $R$ have exactly two common neighbors, $H$ is regular of degree $120$.
We consider the matrices
\begin{equation*}
    S(R) \coloneqq \mathds{1}\mathds{1}^\top-2A(R)\text{ and }S(H) \coloneqq \mathds{1}\mathds{1}^\top-2A(H).
\end{equation*}
There holds $S(R)^2=16I$ and $S(H)_{ij}=S(R)_{i_1j_1}S(R)_{i_2j_2}$ and thus $S(H)^2=256I$.
This yields $A(H)^2=\nicefrac{1}{4}(\mathds{1}\mathds{1}^\top-S(H))^2=64I+56\cdot\mathds{1}\mathds{1}^\top$, which gives the number of common neighbors and, by $\operatorname{trace} A(H)=0$, the eigenvalues.
\end{proof}

Set $\alpha\coloneqq 40\,000$ and $\beta\coloneqq 160$.
For every vertex $i$ in~$V(H)$, let us take a set $A_i$ of cardinality~$\alpha$ and a set $B_i$ of cardinality $\beta$, chosen all pairwise disjoint.
Let $A$ be the union of the sets $A_i$ and $B$ that of the sets~$B_i$.
The graph $\Gamma$, the counterexample to be verified, is obtained from the complete graph on vertex set $A\cup B$ by deleting all edges
\begin{itemize}[nosep]
    \item between $A_i$ and $B_i$ for every vertex $i$ of $H$ and
    \item between $B_i$ and $B_j$ for every edge $ij$ of $H$.
\end{itemize}
The resulting graph $\Gamma$ has $n=256(\alpha+\beta)=10\,280\,960$ vertices.
It is connected, because $A$ is a clique and every vertex in $B$ has a neighbor in~$A$.
The vertices in $A$ and $B$ have degrees
\begin{equation}\label{eq:degrees}
    d_A \coloneqq n-1-\beta
    \quad\text{and}\quad
    d_B \coloneqq n-1-\alpha-120\beta,
\end{equation}
respectively.

\begin{lemma}\label{lem:connectivity}
(i) For distinct vertices $v\in A_i$ and $w\in A_j$ of the graph $\Gamma$, we have
\begin{alignat*}{2}
    \kappa(v,w) &= d_A-\beta &\quad&\text{if } ij\in E(H),\\
    \kappa(v,w) &= d_A &&\text{if } ij\notin E(H).
\intertext{(ii) For distinct vertices $v\in B_i$ and $w\in B_j$ of the graph $\Gamma$, we have}
    \kappa(v,w) &= d_B &&\text{if } i=j,\\
    \kappa(v,w) &\geq d_B-64\beta &&\text{if } i\neq j.
\end{alignat*}
\end{lemma}
\begin{proof}
First, consider the case $i=j$ in (i) or (ii). Then $v$ and $w$ are adjacent twins, so $\kappa(v,w)$ is equal to their common degree.

Now let $v\in A_i$ and $w\in A_j$ with $i\neq j$.
The set $N(v)\cap N(w)$ of common neighbors of $v$ and $w$ consists of all vertices except $v$, $w$, and those in $B_i\cup B_j$.
Together with the edge $vw$, we obtain $|N(v)\cap N(w)|+1=n-1-2\beta=d_A-\beta$ independent $v$-$w$ paths.
If $ij\notin E(H)$, there are $\beta$ further independent paths of the form $vb_jb_iw$ with $b_j\in B_j$ and $b_i\in B_i$.
There cannot be more than those $d_A$ paths, as $v$ has degree $d_A$.
If $ij\in E(H)$, then $vw$ is the only edge between $\{v\}\cup B_j$ and $\{w\}\cup B_i$.
As the latter sets contain all vertices outside $N(v)\cap N(w)$, every $v$-$w$ path other than $vw$ contains a vertex of $N(v)\cap N(w)$.
Thus $\kappa(v,w)\leq|N(v)\cap N(w)|+1=d_A-\beta$.

Let us turn to the case $v\in B_i$ and $w\in B_j$ with $i\neq j$.
By \cref{lem:base-graph}, $120+120-56=184$ vertices of $H$ are adjacent to $i$ or~$j$.
So the common neighbors of $v$ and $w$ are all vertices except $v$, $w$, those in $A_i\cup A_j$, and those in the $184$ respective sets~$B_k$.
If $ij\notin E(H)$, we count $n-2-2\alpha-184\beta$ vertices, and the edge $vw$ provides one additional path.
If $ij\in E(H)$, then $v$ and $w$ themselves are contained in two of the $184$ sets, and we find $n-2\alpha-184\beta$ common neighbors.
In both cases, we have $\alpha$ further independent paths of the form $va_ja_iw$ with $a_j\in A_j$ and $a_i\in A_i$.
Altogether, there are at least $n-1-\alpha-184\beta=d_B-64\beta$ independent $v$-$w$ paths.
\end{proof}

\section{Energy}\label{sec:energy}

\begin{proof}[Proof of \cref{thm:main}]
Consider the graph $\Gamma$ constructed in \cref{sec:construction} and denote $P\coloneqq P(\Gamma)$.
As $\operatorname{trace} P=0$, the positive eigenvalues of $P$ sum up to $\nicefrac{1}{2}\,\mathcal{E}(\Gamma)$.
We use the following variational bound, presented by Horn and Johnson~\cite[Corollary~4.3.39]{horn2013matrix}.
For every set $X$ of orthonormal vectors in $\mathbb{R}^n$, we have
\begin{equation}\label{eq:testvectors}
    \mathcal{E}(\Gamma) \geq 2\sum_{x\in X} x^\top Px.
\end{equation}
We now choose $137$ test vectors~$x$ and estimate their contributions $x^\top Px$.
The first two vectors are $\nicefrac{1}{\sqrt{|A|}}\,\mathds{1}_A$ and $\nicefrac{1}{\sqrt{|B|}}\,\mathds{1}_B$.
The remaining $135$ stem from orthonormal eigenvectors $y$ of $H$ that correspond to the eigenvalue $-8$, by defining
\begin{alignat*}{2}
    x_v &\coloneqq y_i/\sqrt{\alpha} &\quad&\text{for } v\in A_i,\\
    x_v &\coloneqq 0 &&\text{for } v\in B.
\end{alignat*}
As all $y$ are orthonormal and orthogonal to $\mathds{1}$, the $137$ test vectors are orthonormal.

Since $H$ is $120$-regular, \cref{lem:connectivity} implies that the first test vector contributes
\begin{equation*}
    s_A \coloneqq (256\alpha-1)d_A - 120\alpha\beta.
\end{equation*}
Likewise, the second contributes at least
\begin{equation*}
    s_B \coloneqq (\beta-1)d_B + 255\beta(d_B-64\beta) = (256\beta-1)d_B-16\,320\beta^2.
\end{equation*}
Now let $x$ be a test vector stemming from $y$ and let $v\in A_i$.
Then
\begin{align*}
    (Px)_v &= d_A\Big(\underbrace{\sum_{w\in A}x_w}_{=\,0} {}- x_v\Big) - \beta\sqrt{\alpha}\underbrace{\sum_{j:\,ij\in E(H)} y_j}_{=\,-8y_i}
    = (8\alpha\beta-d_A)x_v.
\end{align*}
As $x$ has length one and vanishes on $B$, this yields $x^\top Px=8\alpha\beta-d_A$.
So those $135$ vectors contribute altogether $s_H \coloneqq 135(8\alpha\beta-d_A)$.

By \cref{eq:degrees} and $n=256(\alpha+\beta)$, we obtain
\begin{equation*}
    256\alpha d_A+256\beta d_B = n(n-1)-512\alpha\beta-30\,720\beta^2.
\end{equation*}
As $d_A$ and $d_B$ cannot exceed $n-1$, we conclude that
\begin{align*}
    s_A+s_B+s_H &= 256\alpha d_A+256\beta d_B+(1080-120)\alpha\beta-16\,320\beta^2-136d_A-d_B\\
    &\geq n(n-1)+448\alpha\beta-47\,040\beta^2-137(n-1)\\
    &= (n-1)^2+448\alpha\beta-47\,040\beta^2-136(n-1)\\
    &= (n-1)^2+264\,765\,576.
\end{align*}
By \cref{eq:testvectors}, we obtain $\mathcal{E}(\Gamma)\geq 2(s_A+s_B+s_H)>2(n-1)^2$.
\end{proof}

\begin{titled}{Statement on AI use}
Following the strategy outlined in \cref{sec:introduction}, generative AI (Claude Opus 5.6) assisted in exploring graph constructions, which led to the presented counterexample.
It also assisted in research and manuscript revision.
The author checked all cited sources and takes full responsibility for the mathematical content and presentation of this work.
\end{titled}

\bibliographystyle{plain}
\bibliography{bibliography}

\end{document}